%% file: main.tex
\documentclass[12pt]{iopjournal}
\usepackage{fontspec}
\usepackage{amsmath,amssymb,bm}
\usepackage{booktabs,multirow,tabularx}
\usepackage{caption,subcaption}
\usepackage{placeins}
\usepackage{algorithm,algpseudocode}
\usepackage{siunitx}
\usepackage[numbers,sort&compress]{natbib}
\usepackage{etoolbox}
\usepackage[nameinlink,noabbrev]{cleveref}
\usepackage{setspace}
\usepackage[a4paper,left=25mm,right=25mm,top=25mm,bottom=25mm,headheight=16pt,headsep=7mm]{geometry}
\let\tabular\oldtabular
\fancyhfoffset[L]{0pt}
\renewcommand{\articletype}[1]{\noindent{\small\sffamily #1}\par\vspace{4mm}}
\renewenvironment{abstract}{\par\vspace{10pt}\hrule\vspace{8pt}\noindent\textbf{Abstract}\par\normalsize\ignorespaces}{\par\vspace{8pt}\hrule\vspace{10pt}}

\input{styles/commands}
\hypersetup{hidelinks,pdftitle={A physics--data--knowledge trinity method for three-dimensional electromagnetic point-cloud inversion},pdfauthor={Xianzheng Sun; Jingtai Yang; Weishi Yin; Xudong Yuan},pdfsubject={Preprint}}
\algnewcommand\algorithmicinput{\textbf{Input:}}
\algnewcommand\algorithmicoutput{\textbf{Output:}}

\begin{document}
\articletype{Preprint}
\title{A physics--data--knowledge trinity method for three-dimensional electromagnetic point-cloud inversion}
\input{authors}
\input{sections/00_abstract}
\input{sections/01_introduction}
\input{sections/02_related_work}
\input{sections/03_problem_formulation}
\input{sections/04_method}
\FloatBarrier
\input{sections/05_theoretical_analysis}
\FloatBarrier
\input{sections/05_experiments}
\FloatBarrier
\input{sections/06_conclusion}
\InputIfFileExists{data_availability.tex}{}{}
\bibliographystyle{unsrtnat}
\bibliography{references}
\end{document}

%% file: styles/commands.tex
\newcommand{\Phat}{\widehat{\bm P}}
\newcommand{\yobs}{\bm y_{\mathrm{obs}}}
\newcommand{\ypred}{\widehat{\bm y}}
\newcommand{\cphys}{c_{\mathrm{phys}}}
\newcommand{\pbad}{p_{\mathrm{bad}}}
\newcommand{\Ldata}{\mathcal L_{\mathrm{data}}}
\newcommand{\LKone}{\mathcal L_{\mathrm{K1}}}
\newcommand{\LKtwo}{\mathcal L_{\mathrm{K2}}}
\newcommand{\Ltotal}{\mathcal L_{\mathrm{total}}}

%% file: authors.tex
\author{\fontsize{12}{15}\selectfont
Xianzheng Sun, Jingtai Yang, Weishi Yin and Xudong Yuan\textsuperscript{*}\par}
\par
\affil{\fontsize{10}{12}\selectfont
Changchun University of Science and Technology, Changchun, China\par}
\par\vspace{3mm}
{\fontsize{10}{12}\selectfont\setlength{\parindent}{0pt}
\textsuperscript{*}Corresponding author: Xudong Yuan,
\href{mailto:2024004658@mails.cust.edu.cn}{\nolinkurl{2024004658@mails.cust.edu.cn}}\par
Xianzheng Sun: \href{mailto:2024002850@mails.cust.edu.cn}{\nolinkurl{2024002850@mails.cust.edu.cn}}\par
Jingtai Yang: \href{mailto:2024000394@mails.cust.edu.cn}{\nolinkurl{2024000394@mails.cust.edu.cn}}\par
Weishi Yin: \href{mailto:yinweishi@cust.edu.cn}{\nolinkurl{yinweishi@cust.edu.cn}}\par}

%% file: sections/00_abstract.tex
\begin{abstract}
Three-dimensional electromagnetic inverse scattering must recover geometry and dielectric properties from limited complex-field measurements. We study four-dimensional point-cloud inversion driven by differential responses between target-containing and reference scenes in complex static backgrounds. Limited observations, geometry--material coupling and ill-posedness can produce ambiguous support or infeasible predictions, while network outputs alone do not establish reconstruction reliability. We propose a physics--data--knowledge trinity method. A conditional pointwise denoising diffusion probabilistic model jointly generates three-dimensional coordinates and relative permittivity. During training, a differentiable soft-occupancy representation supports parallel penalties on occupancy ambiguity and predefined geometric and material admissibility. These knowledge constraints regularize the solution space without entering inference. After reconstruction, a dielectric representation bridge and a Maxwell volume-integral-equation forward model produce structured complex residuals to estimate the probability of poor reconstruction and geometric confidence, without modifying the point cloud or backpropagating into reconstruction. Theoretical analysis bounds the distance from soft to binary occupancy and the distance to the predefined admissible set, and shows that structured residuals retain at least as much failure-label information as their scalar compression. In simulations, knowledge regularization reduces occupancy ambiguity while maintaining geometric matching: the F-score at a 20 mm threshold increases from 0.7537 to 0.7750, and permittivity mean absolute error decreases from 0.4094 to 0.3913. Compared with scalar Maxwell residuals, structured residuals increase the area under the receiver operating characteristic curve for failure detection from 0.6917 to 0.9405 and reduce expected calibration error from 0.1171 to 0.0497. Noise experiments characterize the degradation boundaries of calibration and reconstruction as measurement quality decreases. The results demonstrate complementary roles for training-time knowledge constraints and post-reconstruction physical reliability assessment.
\end{abstract}
\keywords{electromagnetic inverse scattering, three-dimensional point clouds, diffusion models, knowledge constraints, physical reliability}

%% file: sections/01_introduction.tex
\section{Introduction}
\label{sec:introduction}

Electromagnetic inverse scattering aims to recover the spatial support and dielectric properties of a target from limited field observations. It is a fundamental problem in non-destructive testing, remote sensing and microwave imaging. Compared with two-dimensional inversion, three-dimensional inversion involves a larger output space, stronger multiple scattering, coupling between geometry and material parameters, and ill-posedness and near-non-uniqueness caused by limited observations. Full-wave iterative methods explicitly exploit Maxwell models but typically require repeated large-scale forward solutions, making high-resolution three-dimensional inversion expensive\citep{zhong2023msdcie}. Learning-based methods transfer part of the online optimization to offline training and offer an alternative route to rapid inversion\citep{guo2023physicsembeddedreview}. For output representation, a point cloud allocates unordered points near the target support and can attach material properties, providing a more compact representation of complex three-dimensional geometry than full-domain voxels\citep{qi2017pointnet}. Mesh-free inversion and conditional diffusion studies have further demonstrated the feasibility of generating three-dimensional attributed point clouds from electromagnetic observations\citep{chen2023meshfree,bi2024diffusionemis,ho2020ddpm}. Building on these studies, we investigate joint recovery of three-dimensional geometry and relative permittivity from differential complex observations $\Delta\bm E=\bm E_{\mathrm{obj}}-\bm E_{\mathrm{ref}}$ between a reference background and a target-containing scene in a complex static environment.

Two distinct challenges remain in this generative three-dimensional point-cloud inversion problem. First, limited electromagnetic observations may correspond to solutions with similar responses but different geometric and material states: $\mathcal F(\bm P_1)\approx\mathcal F(\bm P_2)$ does not necessarily imply $\bm P_1\approx\bm P_2$. In direct point-cloud generation, this near-non-uniqueness can manifest as ambiguous local support, incomplete geometry, coordinates outside the region of interest, permittivity outside the data-supported range, or non-finite values. Purely data-driven generation depends primarily on the training distribution and cannot inherently guarantee that every output lies within an explicit, reasonable geometric and material admissible set. The key question is how to constrain the generated solution space while retaining the flexibility of point-set representations. Second, the reliability of an individual reconstruction is not directly available during inference. Metrics such as Chamfer distance, F-score and permittivity error require ground-truth point clouds and can only be evaluated offline. A network output alone also cannot establish whether the predicted point cloud explains the current measured response. Although a Maxwell forward model provides observational consistency, geometric error, permittivity bias, discretization error and observation noise may produce similar total residual energies while exhibiting different structures across transmitters, receivers, field components, and real and imaginary channels. The second question is therefore how to extract sample-level reliability from the structural patterns of full-wave consistency, rather than interpreting a single residual magnitude directly as confidence. The first challenge concerns the admissibility of a generated solution, and the second concerns its trustworthiness.

Addressing the first challenge requires a permutation-invariant, differentiable and parameter-free representation of regular spatial support for unordered discrete point sets. Mapping a point set to a soft-occupancy grid allows training-time soft constraints on occupancy ambiguity, coordinate bounds, permittivity ranges, occupancy ranges and finiteness, without hard projection or fixed shape templates. This constrains the admissible solution space while retaining generative freedom. For the second challenge, Maxwell residuals should retain transmitter--receiver configuration, field components, real and imaginary channels, residual distributions and statistical structure before scalar compression. Structured complex residuals obtained from a candidate point cloud through a frozen representation bridge and a full-wave forward model can be learned as a probability of high reconstruction error. This provides physical-residual-driven geometric confidence after generation without further point-cloud optimization. We accordingly adopt a physics--data--knowledge trinity framework with separate responsibilities: a conditional pointwise diffusion model learns the inverse mapping from differential observations to four-dimensional point clouds, knowledge regularization constrains the admissible solution space only during training, and the physical model independently assesses sample reliability after reconstruction.

The main contributions are as follows:
\begin{enumerate}
\item We propose a knowledge-regularized conditional diffusion method for three-dimensional electromagnetic point-cloud inversion. A permutation-invariant, differentiable and parameter-free point-set-to-soft-occupancy mapping introduces occupancy-ambiguity reduction and geometric/material admissibility constraints into pointwise denoising diffusion probabilistic model (DDPM) training, directly regularizing unordered four-dimensional point clouds. The knowledge constraints form no inference network and require no iterative projection at test time. Theoretical analysis establishes constant-factor bounds between the occupancy-ambiguity regularizer and distance to the binary occupancy set, and an explicit bound relating the geometric--material penalty to distance from the predefined admissible set.
\item We propose post-reconstruction reliability assessment based on structured Maxwell residuals. The predicted point cloud passes through a frozen representation bridge, Maxwell/volume-integral-equation (VIE) forward computation, structured complex-residual representation and probability calibration. The resulting confidence supports failure detection, calibration, risk ranking and selective prediction. This path neither refines the point cloud nor backpropagates into the reconstruction network, so its performance can be evaluated independently of reconstruction quality. An information-theoretic analysis shows that structured residuals retain no less mutual information about failure labels than their scalar energy compression.
\item We systematically validate the method on the constructed simulation dataset through independent testing, component ablation, physical reliability evaluation, noise stress testing and computational efficiency assessment. K1 reduces occupancy ambiguity while largely maintaining F20, and K2 further improves permittivity out-of-range behaviour. The complete system increases F20 from 0.7537 to 0.7750 and decreases permittivity mean absolute error (MAE) from 0.4094 to 0.3913, although isolated collapsed reconstructions increase the mean Chamfer distance (CD) above that of the data baseline. Compared with scalar residuals, structured residuals increase failure-detection area under the receiver operating characteristic curve (AUROC) from 0.6917 to 0.9405 and decrease expected calibration error (ECE) from 0.1171 to 0.0497. Noise experiments reveal successive boundaries from stable reconstruction to calibration degradation, selective-prediction failure and reconstruction collapse. Efficiency measurements quantify the additional cost of full-wave physical validation.
\end{enumerate}

The resulting workflow combines point-cloud reconstruction, training-time admissible-solution-space regularization and post-reconstruction physical reliability assessment. The remainder of this paper is organized as follows. Section~\ref{sec:related} reviews related work. Section~\ref{sec:problem} defines the electromagnetic observations and point-cloud inversion problem. Section~\ref{sec:method} introduces the trinity method. Section~\ref{sec:theory} analyses the mathematical properties of the knowledge constraints and structured physical residuals. Section~\ref{sec:experiments} presents experiments and results. Section~\ref{sec:conclusion} concludes the paper and discusses limitations and future work.

%% file: sections/02_related_work.tex
\section{Related work}
\label{sec:related}

\subsection{Electromagnetic inverse scattering and physics-embedded inversion}

Electromagnetic inverse scattering recovers the spatial distribution of a medium from limited, noisy scattered fields. Multiple scattering introduces strong nonlinearity, while incomplete observations make the problem ill posed. Born-type approximations reduce computational complexity through weak-scattering assumptions, but their applicability is limited for high contrast or complex backgrounds. Full-wave iterative methods, including the distorted Born iterative method (DBIM), contrast source inversion (CSI), subspace-based optimization method (SOM), and contraction/volume integral equations (CIE/VIE), alternate updates of unknowns between data consistency and prior regularization, generally requiring repeated forward solutions. For inhomogeneous backgrounds, differential CIE and multiscale regularization can mitigate nonlinearity and ill-posedness without explicitly computing the background Green function\citep{zhong2023msdcie}. CIE auxiliary variables can also recover the support of dielectric or metallic targets\citep{bevacqua2024support}. These methods retain explicit scattering mechanisms, but computational cost, initialization sensitivity and discretization dimensionality still limit high-resolution three-dimensional inversion.

Learning-based inversion transfers part of the online optimization cost to offline training. Its integration with physical models broadly includes mappings after physical preprocessing, equation-residual constraints and iterative unrolling\citep{guo2023physicsembeddedreview}. Direct convolutional networks and networks with physical preprocessing can rapidly predict permittivity images, for example by recovering two- or three-dimensional regular grids from scattering data, backprojected quantities or modified contrast\citep{wei2019deeplearning,zhou2021improved}. Other approaches explicitly unroll traditional iterative structures: NeuralBIM learns alternating Born-iteration updates in two-dimensional scenes\citep{shan2023neuralbim}; SOM-Net embeds the Lippmann--Schwinger model into layerwise updates of current and permittivity\citep{liu2022somnet}; and physics-embedded networks use residuals between predicted and observed fields to drive iterative updates\citep{guo2022physicsembedded}. These methods improve consistency between data and equations but are often closely tied to a particular iteration path, regular image discretization or two-dimensional configuration. They place physical computation inside reconstruction, unlike independent physical verification after reconstruction.

\subsection{Data-driven three-dimensional point-cloud inversion}

Two-dimensional images and three-dimensional voxels facilitate convolutional operations but require variables throughout the region of interest; storage and computation increase rapidly with three-dimensional resolution. Point clouds directly describe target support and attributes as unordered point sets. PointNet showed that direct feature learning invariant to point order can avoid unnecessary voxelization\citep{qi2017pointnet}. Point-cloud autoencoders and generative models further demonstrated the use of compact point sets for three-dimensional shape representation and distribution modelling\citep{achlioptas2018pointcloud}. These studies established foundations for point-set learning but do not themselves solve the inverse mapping from electromagnetic observations to material parameters.

For electromagnetic inverse scattering, mesh-free three-dimensional deep inversion has replaced full-domain grids with attributed point clouds and used invertible networks to map between scattering fields and target representations\citep{chen2023meshfree}, establishing the feasibility of point-cloud electromagnetic inversion. DiffusionEMIS further conditions on observed fields and progressively denoises four-dimensional noise into a three-dimensional point cloud carrying spatial coordinates and dielectric properties\citep{bi2024diffusionemis,ho2020ddpm}, thereby modelling complex shapes generatively. Compared with regular voxels, point clouds concentrate representational resources near the target. Nevertheless, directly learned or conditionally generated results remain closely tied to the training distribution. Although existing work may incorporate physical preprocessing or particular structural constraints, a unified treatment of geometric/material admissibility and sample-level physical trustworthiness, with clear and complementary responsibilities relative to reconstruction, remains limited.

\subsection{Prior regularization and physical reliability assessment}

Regularization mitigates non-uniqueness by constraining the admissible solution space. Handcrafted priors such as total variation and total generalized variation exploit piecewise smoothness or higher-order structure to suppress artefacts\citep{bredies2010tgv}; data-driven priors learn more expressive constraints from sample distributions. For example, a deep injective prior restricts permittivity to a low-dimensional manifold learned by a generative model and optimizes it with a scattering forward model at test time\citep{khorashadizadeh2023injective}. Plug-and-play approaches decouple data fidelity and regularization and use pretrained denoisers as learned priors in Gauss--Newton electromagnetic inversion\citep{gao2025pnp}. These methods demonstrate that learned priors and explicit admissibility constraints can improve ill-posed inversion, but most operate on regular images and participate in test-time iteration. Directly generated unordered four-dimensional point clouds require dedicated training-time differentiable constraints on support definiteness, spatial bounds and material ranges.

Physical consistency can also validate a result without further modifying the reconstruction. Existing physics-embedded methods mostly minimize equation or observation residuals in training losses or iterative updates\citep{liu2022somnet,guo2022physicsembedded}. General predictive reliability research instead emphasizes probability calibration\citep{guo2017calibration} or confidence-based selective prediction\citep{geifman2017selective}; such scores need not reflect how well a candidate medium explains measured data through a Maxwell forward model. Thus, reconstruction, admissibility constraints and verification are still often treated separately in three-dimensional electromagnetic point-cloud inversion within complex static backgrounds. We adopt a Data--Knowledge--Physics trinity structure with separate responsibilities: Data recovers geometry and dielectric properties from differential complex electromagnetic observations; Knowledge constrains the geometric/material admissible solution space only during training; and Physics uses full-wave forward residuals to provide sample-level reliability after reconstruction, without modifying point clouds or backpropagating into the reconstruction network.

%% file: sections/03_problem_formulation.tex
\section{Problem formulation}
\label{sec:problem}

\subsection{Electromagnetic observations}

Consider a target within a region of interest $\Omega\subset\mathbb R^3$. Its geometric support and relative permittivity jointly determine the response of the Maxwell forward operator $\mathcal F$. Complex electric-field observations are expressed as
\begin{equation}
  \bm y=\mathcal F(\bm P)+\bm n,
  \label{eq:forward_observation}
\end{equation}
where $\bm P$ denotes the geometric and material state of the target and $\bm n$ represents measurement noise and unmodelled error.

\begin{figure}[!htbp]
\centering
\includegraphics[width=0.76\textwidth]{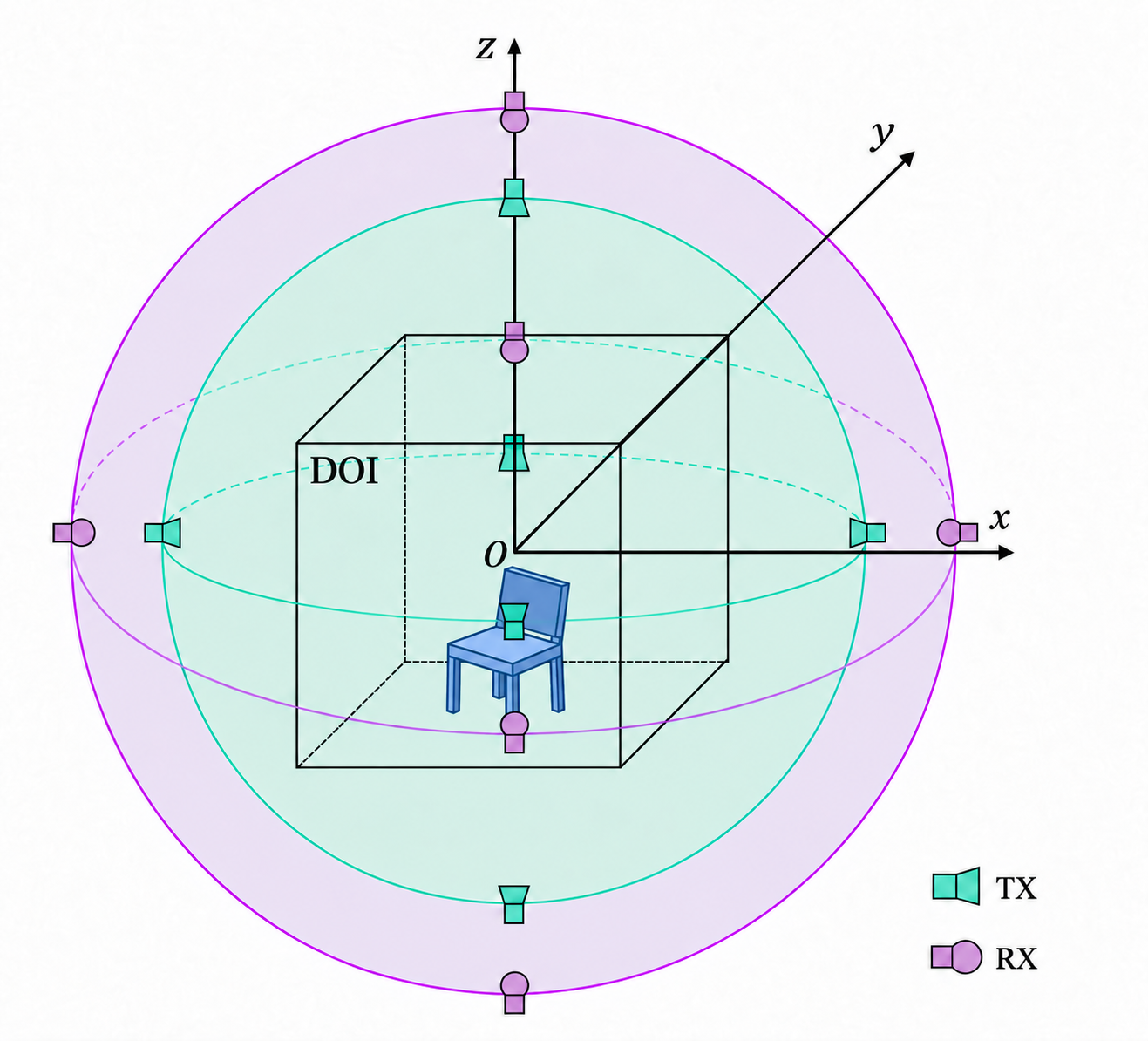}
\caption{Three-dimensional electromagnetic scattering observation environment. The target lies within the domain of interest (DOI), with transmitters and receivers arranged around it. Multicomponent complex electric fields are collected in a common Cartesian coordinate system.}
\label{fig:em_environment}
\end{figure}

The observation system is illustrated in figure~\ref{fig:em_environment}. It operates at $f=\SI{300}{MHz}$ and includes six transmitters and six receivers selected from the receiving array. Each transmitter--receiver pair records the three complex field components $E_x$, $E_y$ and $E_z$. Separating real and imaginary parts gives an input dimension of
\begin{equation}
  6\;\text{Tx}\times6\;\text{Rx}\times3\;\text{components}\times2\;\text{(real/imag)}=216.
  \label{eq:y216_origin}
\end{equation}

Writing the observation tensor as $\bm Y\in\mathbb C^{6\times6\times3}$, the model input is
\begin{equation}
  \widetilde{\bm y}=\operatorname{vec}\!\left([\operatorname{Re}(\bm Y),\operatorname{Im}(\bm Y)]\right)\in\mathbb R^{216},
  \label{eq:y216_pack}
\end{equation}
and is standardized dimension by dimension using training-set statistics.

\subsection{Three-dimensional point-cloud output}

The target is represented by a four-dimensional point cloud with a fixed number of points:
\begin{equation}
  \bm P=\{\bm p_i\}_{i=1}^{N},\qquad
  \bm p_i=(x_i,y_i,z_i,\varepsilon_{r,i}),\qquad N=2048,
  \label{eq:point_representation}
\end{equation}
The first three dimensions are spatial coordinates and the fourth is pointwise relative permittivity, giving $\bm P\in\mathbb R^{2048\times4}$. The dataset assumes homogeneous materials, so the ground-truth permittivity is constant within each target. The model nevertheless retains pointwise permittivity outputs to represent geometry and material jointly in the generated state. The point cloud lies within $[-0.6,0.6]~\mathrm m$ along each coordinate axis and is modelled as an unordered set. Geometry is assessed with set-level metrics, whereas dielectric properties are assessed using within-sample material homogeneity, as defined in section~\ref{sec:experiments}.

The data-driven inverse mapping is written as
\begin{equation}
  \Phat=\mathcal G_{\theta}(\widetilde{\bm y}),
  \label{eq:data_inverse}
\end{equation}
where $\theta$ denotes the generative-model parameters. Because geometry and dielectric properties are coupled in the electromagnetic response, $\mathcal F(\bm P_1)\approx\mathcal F(\bm P_2)$ does not necessarily imply $\bm P_1\approx\bm P_2$. This near-non-uniqueness can appear as ambiguous local structure and biased material estimates.

\subsection{Inversion objective}

We consider both point-cloud reconstruction and sample-level reliability estimation. Given a standardized observation $\widetilde{\bm y}$, the model first generates a predicted point cloud $\Phat$, with structural and admissibility constraints restricting the candidate solution space during training. It then estimates confidence $\cphys$ from the Maxwell consistency of $\Phat$ with the observation. The overall mapping is
\begin{equation}
  \widetilde{\bm y}\longmapsto(\Phat,\cphys),
  \label{eq:three_tasks}
\end{equation}
where $\cphys\in[0,1]$ represents the reliability of the geometric reconstruction. Reliability estimation remains decoupled from point-cloud generation and does not update coordinates or dielectric parameters.

%% file: sections/04_method.tex
\section{Trinity method for three-dimensional electromagnetic point-cloud inversion}
\label{sec:method}

\subsection{Overall framework}

To address the ill-posed joint inversion of geometry and dielectric properties from limited complex electromagnetic observations, we construct a trinity framework comprising data reconstruction, knowledge regularization and physical reliability assessment. The three paths have distinct but connected roles. The data branch learns a generative mapping from differential-field observations to four-dimensional point clouds. The knowledge branch constrains only the single-step clean point-cloud estimates produced by the diffusion model during training, reducing ambiguous and inadmissible solutions. The physical branch operates independently after complete point-cloud generation and estimates sample-level geometric reliability through Maxwell forward consistency. Knowledge therefore enters the data branch through gradients, whereas physical information provides a post-reconstruction quality assessment without modifying the point cloud.

\begin{figure}[!htbp]
\centering
\includegraphics[width=0.99\textwidth]{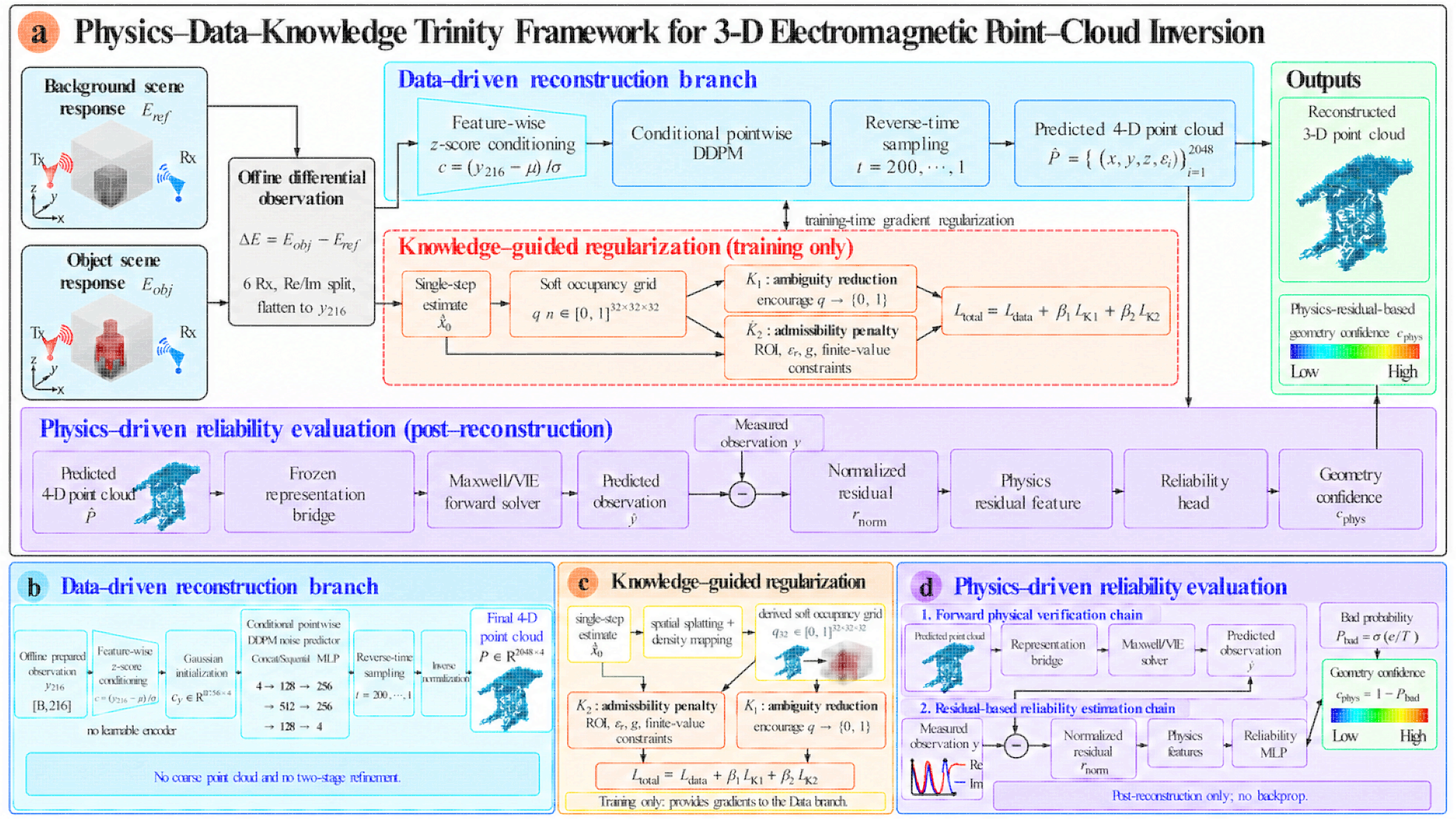}
\caption{Physics--data--knowledge trinity framework for three-dimensional electromagnetic point-cloud inversion. (a) Overall information flow and functional boundaries. (b) Pointwise DDPM reconstruction conditioned on standardized differential observations. (c) Training-time solution-space regularization through soft occupancy. (d) Sample-level reliability assessment driven by a frozen representation bridge, Maxwell/VIE forward computation and structured complex residuals after reconstruction.}
\label{fig:trinity_framework_method}
\end{figure}

Figure~\ref{fig:trinity_framework_method} summarizes the workflow. Panel (a) shows the complete information flow from offline differencing of background and target-containing fields, through conditional diffusion reconstruction and training-time knowledge constraints, to post-reconstruction physical validation. Panel (b) details the data-branch network and sampling process. Panel (c) shows how soft occupancy is constructed from a single-step point-cloud estimate and how the two knowledge losses are computed in parallel. Panel (d) shows the frozen representation bridge, Maxwell/VIE solution, complex-residual representation and reliability calibration chain. All panels follow the same causal boundary: at inference, the data branch generates one $2048\times4$ point cloud, the knowledge branch is inactive, and the physical branch outputs confidence only.

Specifically, complex background and target-containing responses are first differenced under identical transmitter--receiver configurations, then flattened according to equations~\eqref{eq:y216_origin} and~\eqref{eq:y216_pack} into $\widetilde{\bm y}\in\mathbb R^{216}$. The model returns a predicted point cloud $\Phat$ and physical confidence $\cphys$, with overall mapping
\begin{equation}
  \mathcal M(\widetilde{\bm y})=
  \left[
  \mathcal D_{\theta}(\widetilde{\bm y}),
  \mathcal C_{\phi}\!\left(
  \mathcal R\!\left(
  \mathcal F_{\mathrm M}(\mathcal B(\Phat)),\bm y_{\mathrm{obs}}
  \right)\right)
  \right]
  =(\Phat,\cphys),
  \label{eq:trinity_mapping}
\end{equation}
Here $\mathcal D_{\theta}$ is the conditional point-cloud diffusion model, $\mathcal B$ is the frozen point-cloud-to-dielectric representation bridge, $\mathcal F_{\mathrm M}$ is the deterministic Maxwell/VIE forward operator, $\mathcal R$ constructs complex-residual features, and $\mathcal C_{\phi}$ is the probability-calibrated reliability model. Equation~\eqref{eq:trinity_mapping} emphasizes that knowledge regularization is not an additional inference network and that physical validation is not part of the diffusion sampling chain. This decoupling permits separate evaluation of reconstruction quality, solution-space priors and sample-level quality assessment, and avoids treating forward-model discretization errors as deterministic corrections to point coordinates.

\subsection{Conditional diffusion point-cloud inversion}

The data branch follows the pointwise conditional diffusion paradigm\citep{ho2020ddpm,bi2024diffusionemis}. Let $\widetilde y_j$ denote the $j$th dimension of an offline differential observation. Featurewise standardization uses training-set statistics only:
\begin{equation}
  c_j=\frac{\widetilde y_j-\mu_j}{\max(\sigma_j,10^{-12})},
  \qquad j=1,\ldots,216.
  \label{eq:condition_zscore}
\end{equation}
The condition vector $\bm c\in\mathbb R^{216}$ is fed directly to the denoising network with fixed identities for transmitters, same-view receivers, field components, and real and imaginary channels, supplying a shared observation condition to all points.

The target point cloud is represented in diffusion space as $\bm x_0\in\mathbb R^{2048\times4}$. Spatial coordinates retain their numerical values in metres, while relative permittivity is mapped linearly to $[0,1]$ using the training-set bounds. The corresponding inverse normalization is applied after reverse sampling. For a random timestep $t\in\{1,\ldots,T\}$, forward diffusion is
\begin{equation}
  \bm x_t=\sqrt{\bar\alpha_t}\,\bm x_0
  +\sqrt{1-\bar\alpha_t}\,\bm\epsilon,
  \qquad
  \bm\epsilon\sim\mathcal N(\bm 0,\bm I),
  \label{eq:diffusion_forward}
\end{equation}
where $\alpha_t=1-\beta_t$ and $\bar\alpha_t=\prod_{s=1}^{t}\alpha_s$. We use a linear noise schedule with $T=200$ and $\beta_t$ increasing from $10^{-4}$ to $5\times10^{-2}$. The conditional denoiser $\bm\epsilon_{\theta}(\bm x_t,t,\bm c)$ estimates the injected noise in equation~\eqref{eq:diffusion_forward}, with basic training objective
\begin{equation}
  \Ldata=
  \mathbb E_{\bm x_0,t,\bm\epsilon}
  \left[
  \left\|\bm\epsilon-
  \bm\epsilon_{\theta}(\bm x_t,t,\bm c)\right\|_2^2
  \right].
  \label{eq:diffusion_loss}
\end{equation}

The data-driven reconstruction model is a conditional pointwise DDPM. The denoiser shares weights across points, with channel widths
$4\!\rightarrow\!128\!\rightarrow\!256\!\rightarrow\!512\!\rightarrow\!256\!\rightarrow\!128\!\rightarrow\!4$.
Each layer receives both the $216$-dimensional observation condition and timestep features formed from $\beta_t$, $\sin\beta_t$ and $\cos\beta_t$ through conditional affine gating, directly predicting noise in the four-dimensional point state. The common measurement condition thus globally modulates all points, while shared pointwise transformations preserve the unordered nature of the set.

Inference starts from Gaussian noise with the output shape, $\bm x_T\sim\mathcal N(\bm0,\bm I)$, and proceeds for $t=T,\ldots,1$ as
\begin{equation}
  \bm x_{t-1}=\frac{1}{\sqrt{\alpha_t}}
  \left(
  \bm x_t-
  \frac{1-\alpha_t}{\sqrt{1-\bar\alpha_t}}
  \bm\epsilon_{\theta}(\bm x_t,t,\bm c)
  \right)+\sigma_t\bm z,
  \label{eq:diffusion_reverse}
\end{equation}
where $\bm z\sim\mathcal N(\bm0,\bm I)$, the random term is set to zero in the final step, and sampling flexibility is fixed at $0$. After all steps from 200 to 1, inverse normalization of permittivity gives
\begin{equation}
  \Phat=\{(\hat x_i,\hat y_i,\hat z_i,\hat\varepsilon_{r,i})\}_{i=1}^{2048}
  \in\mathbb R^{2048\times4}.
  \label{eq:final_point_cloud}
\end{equation}
The formal inference protocol uses a deterministic sample seed to generate one result per observation, with no multiple-candidate selection, reranking or additional geometric postprocessing. Effects of the knowledge and physics modules are therefore not confounded with candidate-selection gains.

\subsection{Knowledge-constrained solution-space regularization}

The knowledge branch is enabled only during diffusion-model training. Applying geometric constraints directly to a high-noise state $\bm x_t$ would misinterpret the noise schedule as structural defects. Instead, the current noise prediction first gives a single-step clean-state estimate:
\begin{equation}
  \begin{aligned}
  \widehat{\bm x}_0^{\mathrm{norm}}
  &=\frac{\bm x_t-\sqrt{1-\bar\alpha_t}\,
  \bm\epsilon_{\theta}(\bm x_t,t,\bm c)}
  {\sqrt{\bar\alpha_t}},\\
  \widehat{\bm x}_0
  &=\mathcal N_P^{-1}(\widehat{\bm x}_0^{\mathrm{norm}}).
  \end{aligned}
  \label{eq:x0_estimate}
\end{equation}
Here $\mathcal N_P^{-1}$ denotes inverse normalization to physical point-cloud quantities. Coordinate bounds and permittivity ranges are thus defined at physical scales, requiring only one network forward pass rather than unrolling the full 200-step reverse chain for every training batch.

To express local support of an unordered point set in regular space, a $32^3$ grid is defined within the region of interest $[-0.6,0.6]^3~\mathrm m^3$. Let $w_{iv}$ be the trilinear weight contributed by point $i$ to each of its eight neighbouring voxels $v$. Voxel density and soft occupancy are
\begin{equation}
  \rho_v=\sum_{i=1}^{2048}w_{iv},
  \qquad
  q_v=1-\exp(-\rho_v/\tau),
  \qquad \tau=1.
  \label{eq:soft_occupancy}
\end{equation}
This mapping contains no learnable parameters, is invariant to point order, and propagates voxel-loss gradients back to point coordinates through trilinear weights. For finite non-negative density, exponential saturation maps strictly to $q_v\in[0,1)$: $q_v=0$ is attainable, while $q_v=1$ is approached only as $\rho_v\to\infty$. The mapping places occupancy degrees at different point densities on a common scale.

The first knowledge term reduces occupancy ambiguity:
\begin{equation}
  \LKone=\frac{1}{|\mathcal V|}
  \sum_{v\in\mathcal V}q_v(1-q_v),
  \label{eq:k1_loss}
\end{equation}
where $\mathcal V$ contains all $32^3$ voxels. The function is zero at the attainable endpoint $q_v=0$, tends to zero as $q_v\to1$, and reaches its maximum at $q_v=0.5$. It therefore penalizes the most ambiguous occupancy states most strongly. Minimizing it tends to move soft occupancy away from intermediate states towards binary boundaries without imposing a specific target class or topology. It constrains the definiteness of occupancy induced by the current point set, rather than providing additional ground-truth voxel segmentation supervision.

The second knowledge term limits deviation from a predefined geometric--material admissible set. The allowed interval for coordinate $k$ is $[l_k,u_k]=[-0.6,0.6]~\mathrm m$, and the permittivity range supported by the current training data is $[\varepsilon_l,\varepsilon_u]=[1.2000,3.9997]$. Coordinate and permittivity violations use squared soft hinges:
\begin{align}
  \mathcal L_{\mathrm{roi}}
  &=\frac{1}{3N}\sum_{i=1}^{N}\sum_{k=1}^{3}
  \left([l_k-\hat x_{ik}]_+^2+[\hat x_{ik}-u_k]_+^2\right),
  \label{eq:roi_penalty}\\
  \mathcal L_{\varepsilon}
  &=\frac{1}{N}\sum_{i=1}^{N}
  \left([\varepsilon_l-\hat\varepsilon_{r,i}]_+^2+
  [\hat\varepsilon_{r,i}-\varepsilon_u]_+^2\right),
  \label{eq:epsilon_penalty}
\end{align}
where $[a]_+=\max(a,0)$. The implementation also computes an occupancy-range penalty,
$\mathcal L_q=|\mathcal V|^{-1}\sum_v([-q_v]_+^2+[q_v-1]_+^2)$,
and records the fraction of non-finite coordinate, permittivity or occupancy values as $\mathcal L_{\mathrm{finite}}$. Equation~\eqref{eq:soft_occupancy} implies $\mathcal L_q\equiv0$ in exact arithmetic, so this term serves only as a numerical-anomaly check. Thus,
\begin{equation}
  \LKtwo=\mathcal L_{\mathrm{roi}}+
  \mathcal L_{\varepsilon}+\mathcal L_q+
  \mathcal L_{\mathrm{finite}}.
  \label{eq:k2_loss}
\end{equation}
The finiteness term is zero for normal samples and provides an explicit safety penalty when numerical anomalies occur. Training uses no hard projection: $K_2$ guides the network through a soft cost rather than clipping coordinates or permittivity at the output.

$K_1$ and $K_2$ are computed in parallel from the same $\widehat{\bm x}_0$ and its soft occupancy, with no sequential repair relationship. To reduce the influence of unreliable single-step estimates at early high-noise timesteps, each sample is weighted by $w_K(t)=\bar\alpha_t$. The final objective is
\begin{equation}
  \begin{aligned}
  \Ltotal={}&\Ldata+\lambda_1\bar\alpha_t\LKone\\
  &+\lambda_2\bar\alpha_t\LKtwo,\\
  \lambda_1={}&1.2274,\qquad \lambda_2=0.1969.
  \end{aligned}
  \label{eq:total_loss}
\end{equation}
The coefficients are determined by gradient-magnitude calibration on a training subset, making each knowledge term's median gradient norm approximately $5\%$ of the data term and preventing regularization from overwhelming noise prediction early in training. Because the soft-occupancy operator is parameter free, knowledge gradients from equation~\eqref{eq:total_loss} update only the data-branch parameters $\theta$.

\subsection{Maxwell-residual-based reliability estimation}

The physical branch runs after all 200 reverse-sampling steps and restoration of physical scales. The predicted point set first enters the frozen representation bridge $\mathcal B$. This bridge maps points to a $112^3$ regular grid through a deterministic cubic B-spline soft union. A trained, frozen bounded residual refiner then corrects occupancy at $56^3$ resolution before upsampling to the solver grid. Under the homogeneous-material assumption, target permittivity is the median pointwise prediction, $\hat\varepsilon_r=\operatorname{median}_i(\hat\varepsilon_{r,i})$, giving dielectric contrast
\begin{equation}
  \widehat{\bm\chi}=
  \bm q_{\mathcal B}(\Phat)(\hat\varepsilon_r-1),
  \qquad
  \ypred=\mathcal F_{\mathrm M}(\widehat{\bm\chi}).
  \label{eq:physics_bridge}
\end{equation}
The representation bridge receives only the candidate point cloud; it has no access to category, observation, sample identifier or ground truth. Its parameters and the Maxwell/VIE solver remain frozen throughout reliability-model training and final inference. Reliability learning therefore cannot artificially reduce residuals by changing the dielectric representation.

Forward predictions and observations retain their $6\times6\times3$ complex-tensor form. Complex residuals and observation-energy-normalized residuals are
\begin{equation}
  \bm r=\ypred-\yobs,
  \qquad
  \widetilde{\bm r}=\frac{\bm r}
  {\sqrt{\sum_m|y_{\mathrm{obs},m}|^2+10^{-12}}}.
  \label{eq:maxwell_residual}
\end{equation}
The corresponding scalar consistency measure
\begin{equation}
  J_{\mathrm{EM}}=
  \frac{\|\bm r\|_2^2}
  {\|\yobs\|_2^2+10^{-12}}
  =\|\widetilde{\bm r}\|_2^2
  \label{eq:scalar_jem}
\end{equation}
summarizes overall mismatch but discards its distribution across transmitters, receivers, field components, and real and imaginary parts. Geometric errors, material bias, discretization errors and observation noise can yield similar total energy but different channel patterns. We therefore do not directly interpret $J_{\mathrm{EM}}$ as geometric confidence.

To preserve this structure, $\widetilde{\bm r}$ is flattened in a fixed ordering of transmitter, receiver, field component, and real/imaginary channel, yielding $216$ raw residual dimensions. A further $73$ statistics comprise $13$ global amplitude, phase and energy statistics; $6$ transmitter statistics; $6$ receiver statistics; $3$ field-component statistics; $18$ transmitter--component statistics; $18$ receiver--component statistics; and $9$ dispersion and energy-concentration statistics. The final physical features are
\begin{equation}
  \bm z_{\mathrm{phys}}=
  \left[
  \operatorname{vec}(\operatorname{Re}\widetilde{\bm r}),
  \operatorname{vec}(\operatorname{Im}\widetilde{\bm r}),
  \bm s_{73}
  \right]\in\mathbb R^{289}.
  \label{eq:structured_residual}
\end{equation}
All features are standardized using reliability-training-set statistics. The reliability head is a fixed $289\!\rightarrow\!64\!\rightarrow\!16\!\rightarrow\!1$ multilayer perceptron, with LayerNorm after the first hidden layer and Gaussian error linear unit (GELU) activations in the hidden layers. Its output is the poor-reconstruction logit $a_{\phi}(\bm z_{\mathrm{phys}})$.

Reliability labels are defined from the reliability training set alone. A sample is labelled bad when its squared Chamfer distance exceeds that set's 80th-percentile threshold. Neither calibration nor test data enter this threshold. After training, a single temperature $T_{\mathrm{cal}}$ is fitted on an independent calibration set, giving
\begin{equation}
  \pbad=\sigma\!\left(
  \frac{a_{\phi}(\bm z_{\mathrm{phys}})}{T_{\mathrm{cal}}}
  \right),
  \qquad
  \cphys=1-\pbad.
  \label{eq:reliability_mapping}
\end{equation}
Temperature scaling adjusts probability magnitudes without changing sample ranking\citep{guo2017calibration}. Confidence supports risk--coverage analysis and flags low-confidence results, but does not select candidates, refine point clouds or backpropagate into the data branch. The same diffusion output therefore has identical geometry and dielectric properties with physical validation enabled or disabled.

\subsection{Training and inference workflow}

The complete system uses staged training rather than end-to-end training of the full chain. First, the conditional DDPM is trained on paired standardized observations and ground-truth point clouds. At each random timestep, equation~\eqref{eq:x0_estimate} recovers a single-step $\widehat{\bm x}_0$; $K_1$ and $K_2$ are computed in parallel from that estimate and jointly update $\theta$ through equation~\eqref{eq:total_loss}. No Maxwell solver is called in this stage. The representation bridge and reliability head are trained and finalized separately using frozen canonical point-cloud predictions. After qualification, the bridge is frozen; Maxwell/VIE generates complex residuals; the reliability head learns from training-set bad labels; and only the independent calibration set determines $T_{\mathrm{cal}}$. These stages prevent the physical branch from exploiting test errors or modifying reconstruction through backpropagation.

Inference retains only a serial generation--validation path. Differential observations are standardized featurewise, and one Gaussian initial state undergoes 200 reverse-diffusion steps before inverse normalization to $\Phat$. The point cloud then passes through the frozen bridge and Maxwell/VIE solver, forming normalized residuals against the original complex observations and ultimately producing $\cphys$. Algorithm~\ref{alg:trinity_inference} summarizes training and inference.

\begin{algorithm}[!htbp]
\caption{Training and inference of the trinity model}
\label{alg:trinity_inference}
\small
\begin{algorithmic}[1]
\Statex \algorithmicinput Offline differential observation $\widetilde{\bm y}$; ground-truth point cloud $\bm x_0$ during training
\Statex \algorithmicoutput Predicted point cloud $\Phat$ and physical confidence $\cphys$
\If{training the data branch}
\State Standardize features to obtain $\bm c$; sample $t$ and $\bm\epsilon$
\State Construct $\bm x_t$ using equation~\eqref{eq:diffusion_forward} and predict noise
\State Obtain physical-scale $\widehat{\bm x}_0$ using equation~\eqref{eq:x0_estimate}
\State Construct $32^3$ soft occupancy $\bm q$ by trilinear splatting
\State Compute $\LKone$ and $\LKtwo$ in parallel; update $\theta$ using equation~\eqref{eq:total_loss}
\Else
\State Complete 200 reverse-sampling steps from $\bm x_T\sim\mathcal N(\bm0,\bm I)$
\State Apply inverse normalization to obtain the single prediction $\Phat$
\State Compute $\bm z_{\mathrm{phys}}$ using frozen $\mathcal B$ and $\mathcal F_{\mathrm M}$
\State Obtain $\cphys$ using equation~\eqref{eq:reliability_mapping}
\State \Return $(\Phat,\cphys)$
\EndIf
\end{algorithmic}
\end{algorithm}

%% file: sections/05_theoretical_analysis.tex
\section{Theoretical analysis}
\label{sec:theory}

We analyse three core properties in soft-occupancy space, the geometric--material admissible set and Maxwell-residual space. These correspond to support-definiteness constraints, admissibility constraints and physical reliability representations, respectively. The results characterize the proposed mechanisms and do not establish global uniqueness of the limited-observation inverse problem.

\subsection{Soft occupancy and occupancy-ambiguity regularization}

For soft occupancy $\bm q$ defined by equation~\eqref{eq:soft_occupancy}, define the ideal binary occupancy set and its $L_1$ distance as
\begin{equation}
  \mathcal B_{\mathrm{occ}}=\{0,1\}^{|\mathcal V|},\qquad
  \operatorname{dist}_1(\bm q,\mathcal B_{\mathrm{occ}})
  =\min_{\bm b\in\mathcal B_{\mathrm{occ}}}\|\bm q-\bm b\|_1.
  \label{eq:binary_occupancy_distance}
\end{equation}

\par\medskip\noindent\textbf{Proposition 1 (Permutation invariance and binary-distance bounds).}
For any permutation $\pi$ of point indices,
$\bm q(\bm P_{\pi})=\bm q(\bm P)$ and $\LKone(\bm P_{\pi})=\LKone(\bm P)$, and
\begin{equation}
  \frac{1}{2|\mathcal V|}
  \operatorname{dist}_1(\bm q,\mathcal B_{\mathrm{occ}})
  \leq \LKone
  \leq
  \frac{1}{|\mathcal V|}
  \operatorname{dist}_1(\bm q,\mathcal B_{\mathrm{occ}}).
  \label{eq:k1_binary_distance_bound}
\end{equation}

\par\noindent\textit{Proof.}
Permutation does not change a finite sum, so $\rho_v(\bm P_{\pi})=\sum_iw_{\pi(i)v}=\sum_iw_{iv}=\rho_v(\bm P)$; hence both $\bm q$ and $\LKone$ are invariant. Let $d_v=\min(q_v,1-q_v)$. For both $q_v\leq1/2$ and $q_v\geq1/2$, $d_v/2\leq q_v(1-q_v)\leq d_v$. Summing and using $\operatorname{dist}_1(\bm q,\mathcal B_{\mathrm{occ}})=\sum_vd_v$ gives equation~\eqref{eq:k1_binary_distance_bound}.\hfill$\square$

Thus $K_1$ measures, up to constant factors, the distance from soft occupancy to the ideal binary occupancy set while preserving permutation invariance of unordered point sets. This characterizes occupancy definiteness and is not equivalent to exact recovery of the true support.

\subsection{Geometric--material admissibility constraints}

Let $\widehat{\bm x}_0\in\mathbb R^{N\times4}$ and $\Omega=[-0.6,0.6]^3~\mathrm m^3$. Using the training-data-supported permittivity interval $[\varepsilon_l,\varepsilon_u]=[1.2000,3.9997]$, define
\begin{equation}
  \mathcal A=\Omega^N\times[\varepsilon_l,\varepsilon_u]^N,
  \qquad
  \operatorname{dist}_2(\widehat{\bm x}_0,\mathcal A)
  =\inf_{\bm Z\in\mathcal A}
  \|\widehat{\bm x}_0-\bm Z\|_{\mathrm F}.
  \label{eq:admissible_distance}
\end{equation}
The distance is defined in the joint numerical coordinate--permittivity representation used by the model.

\par\medskip\noindent\textbf{Proposition 2 (Distance bound for the predefined admissible set).}
If all coordinate and permittivity components of $\widehat{\bm x}_0$ are finite, then
\begin{equation}
  \operatorname{dist}_2^2(\widehat{\bm x}_0,\mathcal A)
  =3N\mathcal L_{\mathrm{roi}}+N\mathcal L_{\varepsilon}
  \leq3N\LKtwo,
  \label{eq:k2_admissible_bound}
\end{equation}
and consequently $\operatorname{dist}_2(\widehat{\bm x}_0,\mathcal A)\leq\sqrt{3N\LKtwo}$.

\par\noindent\textit{Proof.}
For scalar $u$ and a closed interval $[a,b]$,
$\operatorname{dist}^2(u,[a,b])=[a-u]_+^2+[u-b]_+^2$.
Since $\mathcal A$ is a Cartesian product of componentwise intervals, projection is computed componentwise. Together with the normalization in equations~\eqref{eq:roi_penalty} and~\eqref{eq:epsilon_penalty}, this gives the equality in equation~\eqref{eq:k2_admissible_bound}. The upper bound follows because $\LKtwo=\mathcal L_{\mathrm{roi}}+\mathcal L_{\varepsilon}+\mathcal L_q+\mathcal L_{\mathrm{finite}}$ and all terms are non-negative.\hfill$\square$

Thus $K_2$ explicitly bounds deviation from the predefined geometric--material admissible set. This set is defined by the current region of interest and data-supported material range; it is not a universal admissible set for all Maxwell media.

\subsection{Information retention of structured Maxwell residuals}

By equations~\eqref{eq:scalar_jem} and~\eqref{eq:structured_residual}, the scalar Maxwell residual is a deterministic function of the structured physical features:
\begin{equation}
  J_{\mathrm{EM}}=g(\bm z_{\mathrm{phys}}).
  \label{eq:scalar_from_structured}
\end{equation}
Let $B_{\mathrm{bad}}\in\{0,1\}$ denote the poor-quality label used for reliability training.

\par\medskip\noindent\textbf{Proposition 3 (Non-increase of information under scalar residual compression).}
The mutual information of structured residuals and scalar energy with the poor-quality label satisfies
\begin{equation}
  I(B_{\mathrm{bad}};J_{\mathrm{EM}})
  \leq I(B_{\mathrm{bad}};\bm z_{\mathrm{phys}}).
  \label{eq:residual_information_bound}
\end{equation}

\par\noindent\textit{Proof.}
Since $J_{\mathrm{EM}}=g(\bm z_{\mathrm{phys}})$, the Markov chain $B_{\mathrm{bad}}\rightarrow\bm z_{\mathrm{phys}}\rightarrow J_{\mathrm{EM}}$ holds. The result follows immediately from the data processing inequality\citep{cover2006elements}.\hfill$\square$

Compressing structured complex Maxwell residuals into one energy scalar cannot increase their information about failure labels. This supports retaining transmitter, receiver, field-component, and real/imaginary-channel structure before reliability learning, but does not guarantee a higher AUROC for a finite-sample classifier.

These results characterize the occupancy-definiteness constraint imposed by $K_1$, the control of deviation from a predefined geometric--material admissible set by $K_2$, and the information retained by structured Maxwell residuals relative to scalar compression. They explain the central mathematical roles of knowledge regularization and physical reliability assessment.

%% file: sections/05_experiments.tex
\section{Experiments, results and discussion}
\label{sec:experiments}

We evaluate the proposed method through test reconstruction, component effects, physical reliability and degradation under noise. Reconstruction experiments assess three-dimensional geometry and dielectric properties; ablation examines the knowledge constraints; reliability experiments compare Maxwell-residual representations; and noise experiments investigate failure boundaries.

\begin{table}[!t]
  \centering
  \caption{Dataset partitions and their uses.}
  \label{tab:experiment_setup}
  \footnotesize
  \setlength{\tabcolsep}{3pt}
  \renewcommand{\arraystretch}{1.05}
  \begin{tabularx}{\columnwidth}{@{}l c X@{}}
    \toprule
    Subset & Samples & Purpose \\
    \midrule
    Reconstruction training & 4800 & Point-cloud generative-model training \\
    Reconstruction validation & 800 & Model selection \\
    Reliability training & 1024 & Reliability-model training \\
    Reliability calibration & 256 & Probability calibration \\
    Reliability test & 256 & Independent reliability evaluation \\
    Reconstruction test & 1200 & Three-dimensional inversion testing \\
    \bottomrule
  \end{tabularx}
\end{table}

\subsection{Experimental setup}

The constructed simulation dataset uses three-dimensional object models from ShapeNetCore.v2 as geometric sources, converts them into scatterers with homogeneous internal relative permittivity, and obtains complex differential observations between target-containing and reference air-background fields using numerical three-dimensional full-wave VIE forward scattering simulations. Interior volume sampling consistent with the forward-modelled target provides four-dimensional point clouds containing spatial coordinates and relative permittivity as supervised labels. The dataset includes eight categories: airplane, cabinet, car, chair, lamp, sofa, table and watercraft. Each sample is represented by a $2048\times4$ point cloud. Point-cloud reconstruction uses 4800 training and 800 validation samples. The reliability model uses separate, mutually independent training, calibration and test sets of 1024, 256 and 256 samples, respectively. Table~\ref{tab:experiment_setup} summarizes these partitions and their uses.

The diffusion process has 200 steps and is optimized with AdamW. Training proceeds in two stages: the terminal denoising layers are first trained for 8 epochs at a learning rate of $2\times10^{-5}$; the entire denoising model is then fine-tuned for up to 32 epochs at $5\times10^{-6}$, with model selection based on validation performance.

Geometric reconstruction is evaluated using squared Chamfer distance (CD), F-score at a $\SI{20}{mm}$ threshold (F20), precision and recall. Because targets are homogeneous, all true points in one sample share the same relative permittivity $\varepsilon_{\mathrm{obj}}$. Permittivity MAE and mean squared error (MSE) are defined as
\begin{equation}
  \begin{aligned}
    \mathrm{MAE}_{\varepsilon}
      &=\frac{1}{N}\sum_{i=1}^{N}\left|\hat{\varepsilon}_{r,i}-\varepsilon_{\mathrm{obj}}\right|,\\
    \mathrm{MSE}_{\varepsilon}
      &=\frac{1}{N}\sum_{i=1}^{N}\left(\hat{\varepsilon}_{r,i}-\varepsilon_{\mathrm{obj}}\right)^2,
  \end{aligned}
  \label{eq:epsilon_metrics}
\end{equation}
where $N=2048$, $\hat{\varepsilon}_{r,i}$ is the dielectric property carried by predicted point $i$, and $\varepsilon_{\mathrm{obj}}$ is the uniform true relative permittivity of that sample's target. Since $\varepsilon_{\mathrm{obj}}$ is constant across all true points within a sample, equation~\eqref{eq:epsilon_metrics} depends only on the set of predicted pointwise permittivities. It is therefore permutation invariant and requires no pointwise correspondence between predicted and true clouds. Knowledge constraints are assessed using K1 ambiguity and the $\varepsilon$ violation rate. Reliability metrics include AUROC, area under the precision--recall curve (AUPRC), Spearman correlation, Brier score, expected calibration error (ECE) and area under the risk--coverage curve (AURC).

\subsection{Test results}

\begin{figure}[!htbp]
\centering
\includegraphics[width=0.92\textwidth]{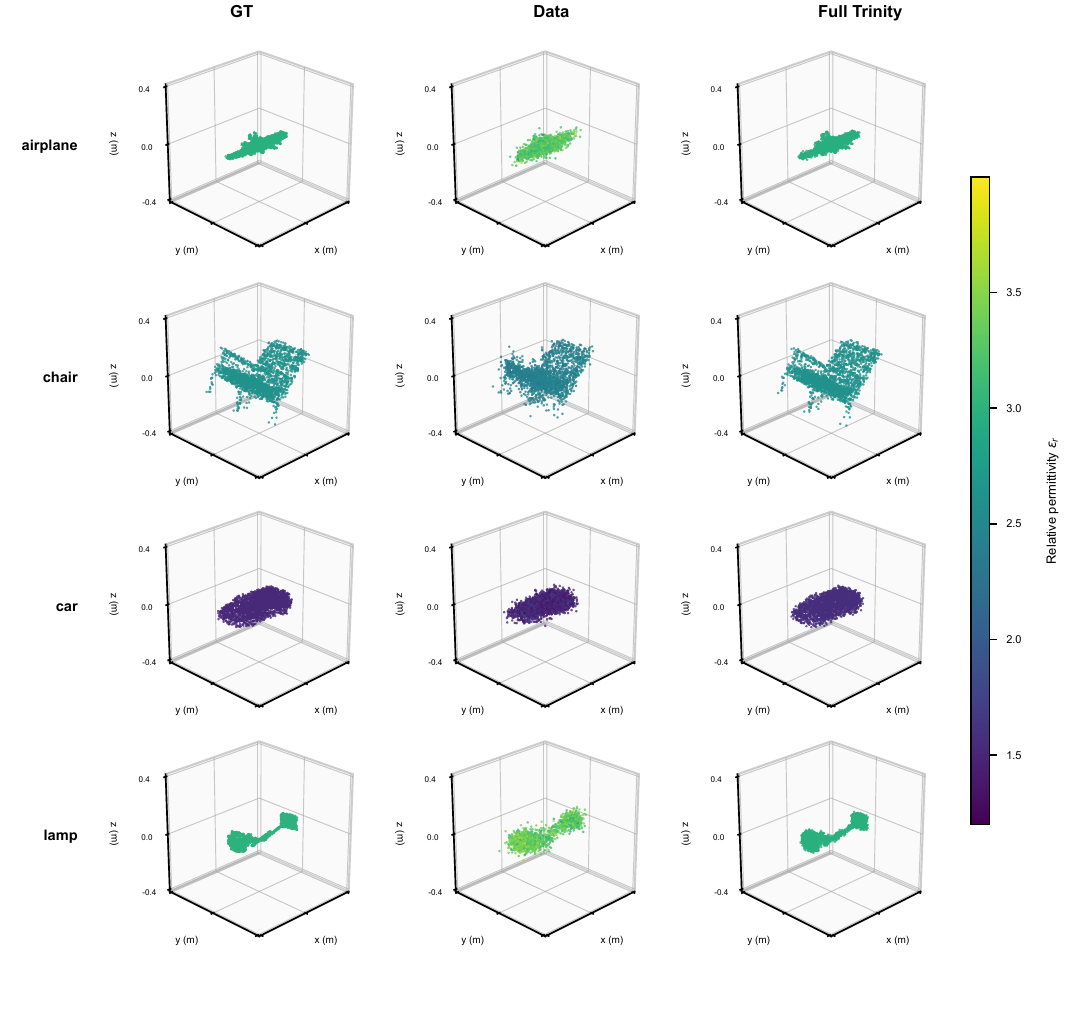}
\caption{Qualitative three-dimensional electromagnetic point-cloud inversion results for fixed samples. Columns show ground truth (GT), the data-driven model and the trinity model. Rows show airplane, chair, car and lamp samples. All results share coordinate ranges and a relative-permittivity colour scale.}
\label{fig:main_reconstruction}
\end{figure}

Table~\ref{tab:main_results} reports quantitative results on 1200 independent test samples, and figure~\ref{fig:main_reconstruction} shows qualitative results for fixed samples. Compared with the data-driven model, the trinity model increases F20 from 0.7537 to 0.7750 and decreases permittivity MAE from 0.4094 to 0.3913. Mean CD increases from $1.333\times10^{-3}$ to $1.693\times10^{-3}$, mainly because of one collapsed lamp reconstruction; these results therefore do not support a claim of uniformly improved geometric error. Permittivity metrics follow equation~\eqref{eq:epsilon_metrics}: under the homogeneous-material assumption, each predicted point's dielectric property is compared with the sample's uniform true material parameter $\varepsilon_{\mathrm{obj}}$, making the evaluation independent of point order.

Qualitatively, slender structures in airplane and lamp remain continuous, chair backrests and supports are identifiable, and compact car boundaries are largely recovered. Compared with the data-driven results, the trinity model reduces some local point dispersion while maintaining similar dielectric-property distributions.

\begin{table}[!htbp]
  \centering
  \caption{Three-dimensional point-cloud inversion results on the independent test set.}
  \label{tab:main_results}
  \footnotesize
  \setlength{\tabcolsep}{1.5pt}
  \renewcommand{\arraystretch}{1.05}
  \begin{tabular*}{\columnwidth}{@{\extracolsep{\fill}}lcccccc@{}}
    \toprule
    & \multicolumn{4}{c}{Geometry} & \multicolumn{2}{c}{Permittivity} \\
    \cmidrule(lr){2-5}\cmidrule(lr){6-7}
    Model & CD$\downarrow$ & F20$\uparrow$ & Prec.$\uparrow$ & Rec.$\uparrow$ & MAE$_\varepsilon\downarrow$ & MSE$_\varepsilon\downarrow$ \\
    \midrule
    Data-driven & \textbf{0.001333} & 0.7537 & 0.7247 & 0.7978 & 0.4094 & 0.3438 \\
    Trinity & 0.001693 & \textbf{0.7750} & \textbf{0.7510} & \textbf{0.8111} & \textbf{0.3913} & \textbf{0.3297} \\
    \bottomrule
  \end{tabular*}
\end{table}

\FloatBarrier

\subsection{Component ablation}

All configurations use identical data partitions, initialization and training budgets, varying only whether K1, K2 and physical reliability are enabled. Table~\ref{tab:ablation} presents the ablation results.

\begin{table}[!htbp]
  \centering
  \caption{Ablation results for different component configurations.}
  \label{tab:ablation}
  \footnotesize
  \setlength{\tabcolsep}{2.5pt}
  \renewcommand{\arraystretch}{1.05}
  \begin{tabular*}{\columnwidth}{@{\extracolsep{\fill}}lccccc@{}}
    \toprule
    & \multicolumn{2}{c}{Reconstruction} & \multicolumn{2}{c}{Knowledge} & \multicolumn{1}{c}{Reliability} \\
    \cmidrule(lr){2-3}\cmidrule(lr){4-5}\cmidrule(lr){6-6}
    Configuration & CD$\downarrow$ & F20$\uparrow$ & K1$\downarrow$ & Violation (\%)$\downarrow$ & AUROC$\uparrow$ \\
    \midrule
    Data & 8.9693 & 0.7663 & 3.5551 & 1.5247 & -- \\
    Data+K1 & 8.8716 & \textbf{0.7672} & \textbf{3.4698} & 1.5224 & -- \\
    Data+K2 & 8.9694 & 0.7663 & 3.5564 & 1.5171 & -- \\
    Data+K1+K2 & \textbf{8.8713} & \textbf{0.7672} & 3.4712 & \textbf{1.5160} & -- \\
    Data+physics & 8.9693 & 0.7663 & 3.5551 & 1.5247 & \textbf{0.9167} \\
    Full model & \textbf{8.8713} & \textbf{0.7672} & 3.4712 & \textbf{1.5160} & 0.9099 \\
    \bottomrule
  \end{tabular*}
  \parbox{\columnwidth}{\vspace{1pt}\footnotesize Note: CD, K1 ambiguity and the $\varepsilon$ violation rate are expressed in $10^{-4}$, $10^{-3}$ and percent, respectively.}
\end{table}

With K1, occupancy ambiguity decreases from 3.5551 to 3.4698 while F20 is almost unchanged, indicating that the constraint mainly improves support definiteness. K2 further reduces the $\varepsilon$ violation rate, providing a complementary constraint on dielectric admissibility. Adding physical reliability does not change CD or F20; its contribution is identifying poor reconstructions, as examined next.

\subsection{Physical reliability}

Reliability experiments compare scalar Maxwell residuals with the full structured residual representation. The independent test set contains 256 samples, classified as 68 failures and 188 normal samples using the 80th-percentile training CD threshold. Probability calibration and final evaluation use independent data.

\begin{table}[!htbp]
  \centering
  \caption{Reliability comparison of scalar and structured residual representations.}
  \label{tab:physics_reliability}
  \footnotesize
  \setlength{\tabcolsep}{2.5pt}
  \renewcommand{\arraystretch}{1.05}
  \begin{tabular*}{\columnwidth}{@{\extracolsep{\fill}}lcccccc@{}}
    \toprule
    & \multicolumn{3}{c}{Discrimination and ranking} & \multicolumn{3}{c}{Calibration and selection} \\
    \cmidrule(lr){2-4}\cmidrule(lr){5-7}
    Representation & AUROC$\uparrow$ & AUPRC$\uparrow$ & Spearman$\uparrow$ & Brier$\downarrow$ & ECE$\downarrow$ & AURC$\downarrow$ \\
    \midrule
    Scalar & 0.6917 & 0.4833 & 0.4264 & 0.2023 & 0.1171 & $8.726\!\times\!10^{-4}$ \\
    Structured & \textbf{0.9405} & \textbf{0.8942} & \textbf{0.7220} & \textbf{0.0806} & \textbf{0.0497} & $\bm{6.302\!\times\!10^{-4}}$ \\
    \bottomrule
  \end{tabular*}
\end{table}

\begin{figure}[!htbp]
\centering
\includegraphics[width=0.85\textwidth]{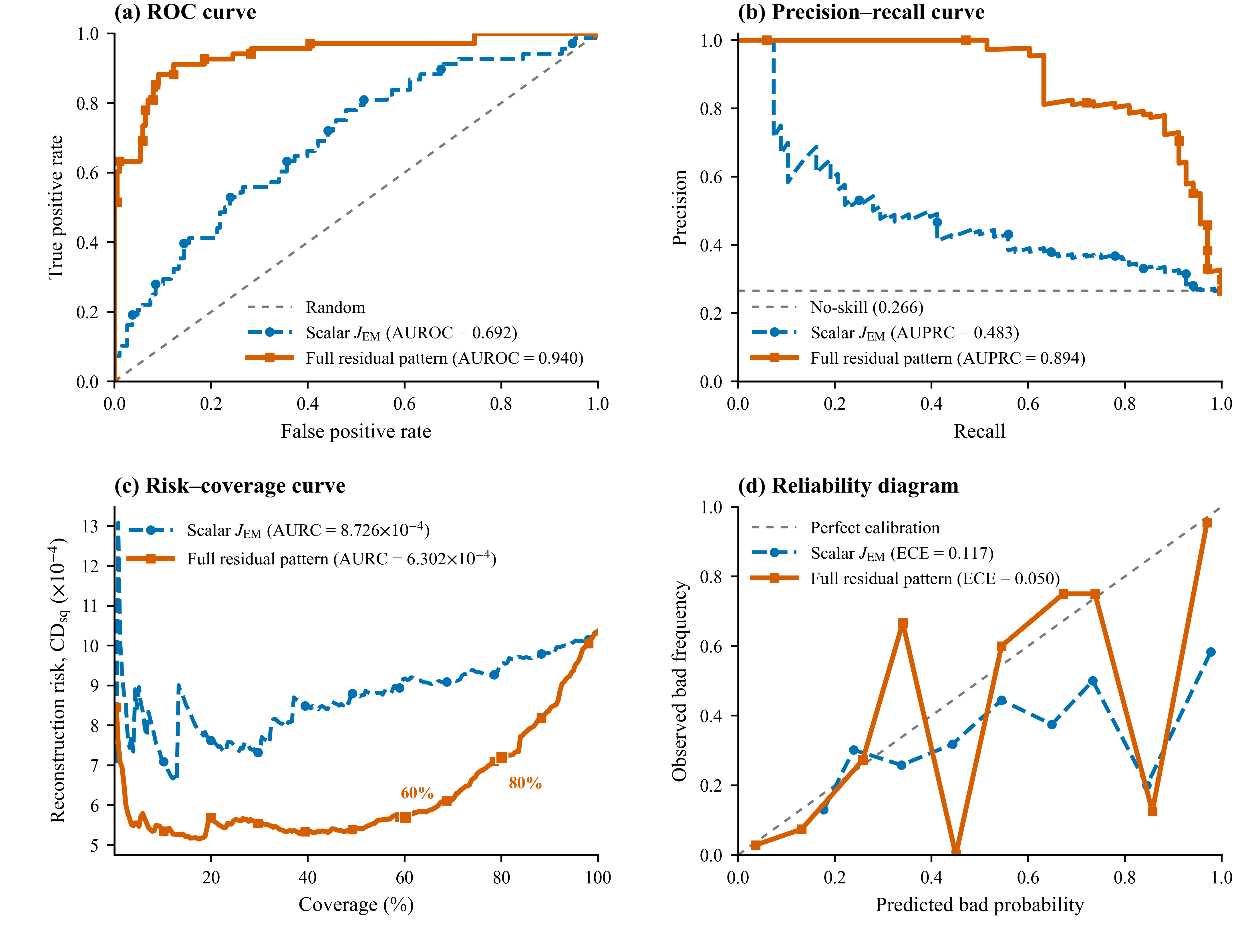}
\caption{Physical reliability evaluation. (a) Receiver operating characteristic curve. (b) Precision--recall curve. (c) Risk--coverage curve. (d) Reliability diagram.}
\label{fig:physics_reliability_results}
\end{figure}

As shown in table~\ref{tab:physics_reliability} and figure~\ref{fig:physics_reliability_results}, structured residuals increase AUROC from 0.6917 to 0.9405; the paired-bootstrap 95\% confidence interval for this increase is $[0.1760,0.3235]$. AUPRC increases from 0.4833 to 0.8942. Spearman correlation with geometric error reaches 0.7220, while Brier score and ECE decrease to 0.0806 and 0.0497, respectively. Thus channel-resolved complex residuals improve both failure ranking and probability calibration.

In selective prediction, retaining the highest-confidence 80\% and 60\% of samples reduces CD risk by 30.484\% and 45.030\%, respectively, relative to full coverage. AURC decreases from $8.726\times10^{-4}$ to $6.302\times10^{-4}$. These results indicate that spatial and channel structures in Maxwell residuals contain reconstruction-failure information and can prioritize unreliable predictions. Their role is quality assessment rather than direct point-cloud correction.

\subsection{Noise experiments}

\begin{figure}[!htbp]
\centering
\includegraphics[width=0.85\textwidth]{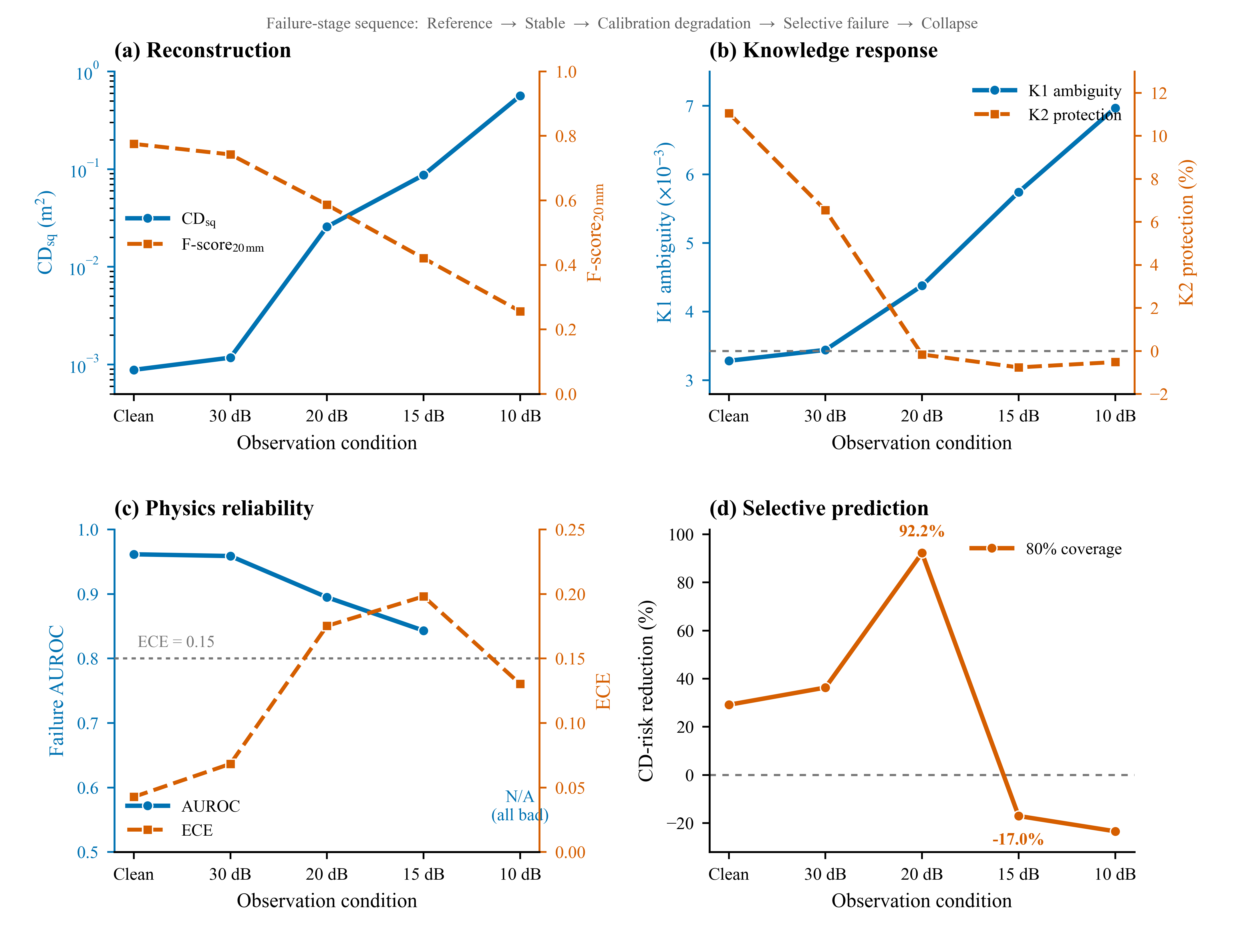}
\caption{Reconstruction quality, knowledge-constraint responses and physical reliability under noise. (a) Reconstruction quality. (b) Knowledge-constraint responses. (c) Failure discrimination and calibration. (d) Selective prediction.}
\label{fig:noise_failure_boundary}
\end{figure}

Reconstruction quality, knowledge-constraint responses and physical reliability are evaluated without noise and at signal-to-noise ratios (SNRs) of 30, 20, 15 and 10 dB. Table~\ref{tab:noise} gives key metrics, and figure~\ref{fig:noise_failure_boundary} shows their variation with SNR.

\begin{table}[!htbp]
  \centering
  \caption{Reconstruction and reliability under different noise conditions.}
  \label{tab:noise}
  \footnotesize
  \setlength{\tabcolsep}{2.5pt}
  \renewcommand{\arraystretch}{1.05}
  \begin{tabular*}{\columnwidth}{@{\extracolsep{\fill}}lccccc@{}}
    \toprule
    & \multicolumn{2}{c}{Reconstruction} & \multicolumn{2}{c}{Reliability} & \multicolumn{1}{c}{Selective prediction} \\
    \cmidrule(lr){2-3}\cmidrule(lr){4-5}\cmidrule(lr){6-6}
    SNR & CD$\downarrow$ & F20$\uparrow$ & AUROC$\uparrow$ & ECE$\downarrow$ & Risk reduction (\%)$\uparrow$ \\
    \midrule
    No noise & 0.000883 & 0.7753 & 0.9615 & 0.0427 & 29.174 \\
    30 dB & 0.001177 & 0.7425 & 0.9588 & 0.0683 & 36.327 \\
    20 dB & 0.025706 & 0.5866 & 0.8950 & 0.1752 & 92.230 \\
    15 dB & 0.087120 & 0.4208 & 0.8432 & 0.1981 & $-17.020$ \\
    10 dB & 0.562619 & 0.2564 & -- & 0.1303 & $-23.381$ \\
    \bottomrule
  \end{tabular*}
  \parbox{\columnwidth}{\vspace{1pt}\footnotesize Note: Risk reduction is the percentage reduction in CD risk at 80\% coverage relative to full coverage. At 10 dB, all samples are labelled failures, so AUROC is undefined.}
\end{table}

The model exhibits clear stages of degradation as SNR decreases. At 30 dB, reconstruction and reliability remain broadly stable. At 20 dB, AUROC remains 0.8950 but ECE rises to 0.1752, indicating deteriorating probability calibration. At 15 dB, risk reduction at 80\% coverage becomes $-17.020\%$, so selective prediction is no longer effective. At 10 dB, reconstruction error increases sharply and the system enters a collapse regime. K1 ambiguity also increases with noise. K2 improves permittivity-range behaviour under noiseless and mildly noisy conditions, but stronger noise and distribution shift still affect admissibility constraints. Benefits of knowledge constraints in noiseless conditions therefore cannot be directly extrapolated to robustness under strong noise.

\subsection{Computational efficiency}

Computational efficiency is measured on an NVIDIA GeForce RTX 4060 Laptop GPU at batch size 1. Each method is warmed up for 20 runs, followed by three rounds over 20 fixed test samples. CUDA synchronization is performed before and after timing; disk reading, model loading and dataset construction are excluded. Table~\ref{tab:complexity} reports mean latency over 60 measured runs and peak inference memory.

\begin{table}[!htbp]
  \centering
  \caption{Model complexity and runtime cost.}
  \label{tab:complexity}
  \footnotesize
  \setlength{\tabcolsep}{2.5pt}
  \renewcommand{\arraystretch}{1.05}
  \begin{tabular*}{\columnwidth}{@{\extracolsep{\fill}}lcccc@{}}
    \toprule
    & \multicolumn{1}{c}{Model size} & \multicolumn{3}{c}{Inference cost} \\
    \cmidrule(lr){2-2}\cmidrule(lr){3-5}
    Module & Parameters (M) & Time (s) & Physics cost (s) & Memory (MiB) \\
    \midrule
    Data-driven & 0.894 & 0.728 & -- & 1007 \\
    Data+knowledge & 0.894 & 0.730 & -- & 1007 \\
    Physical validation & 0.020 & 5.379 & 5.379 & 3042 \\
    Full model & 0.913 & 6.202 & 5.472 & 3042 \\
    \bottomrule
  \end{tabular*}
\end{table}

K1/K2 are parameter-free training regularizers, so the knowledge-constrained and data-driven models have the same parameter count and nearly identical inference latency and memory use. Physical validation in the full model adds 5.472 s/sample, accounting for 88.2\% of end-to-end latency. Peak memory is likewise dominated by exact Maxwell forward computation. Parameter counts include only trainable tensors in the reconstruction network and reliability head; the frozen representation bridge and parameter-free Maxwell solver are excluded.

%% file: sections/06_conclusion.tex
\section{Conclusion}
\label{sec:conclusion}

We have proposed a physics--data--knowledge trinity framework with separate responsibilities for joint recovery of three-dimensional geometry and dielectric properties from limited differential complex electromagnetic observations, together with reliability assessment of individual reconstructions. The data branch learns the observation-to-four-dimensional-point-cloud inverse mapping with a conditional pointwise DDPM. Knowledge constraints restrict the solution space through differentiable soft-occupancy regularization only during training. After reconstruction, physical verification evaluates sample-level reliability using structured Maxwell/VIE residuals. The three components respectively perform reconstruction, regularization and verification.

Independent testing shows that knowledge regularization improves support definiteness and dielectric admissibility: the full model increases F20 from 0.7537 to 0.7750 and decreases permittivity MAE from 0.4094 to 0.3913. Structured Maxwell residuals increase failure-detection AUROC from 0.6917 to 0.9405. The theoretical analysis provides mathematical foundations through binary occupancy distance, the predefined geometric--material admissible set and information retention in Maxwell residuals. These separate roles demonstrate that data-driven reconstruction, training-time knowledge regularization and post-reconstruction physical verification can act complementarily at different stages without forcing all three into one end-to-end optimization.

The present study is limited to numerical simulations, a single-frequency configuration with limited transmitters and receivers, and homogeneous dielectric materials. Full-wave Maxwell/VIE verification also introduces additional computational cost. The available evidence supports three-dimensional geometry--permittivity inversion and sample-level reliability assessment under this configuration. Future work will examine real measurements, multifrequency observations and spatially inhomogeneous materials, and develop more efficient physical reliability assessment while retaining valid physical evidence. We will also further analyse identifiability and stability of the learned inverse mapping under limited observations.

%% file: data_availability.tex
\section*{Competing interests}
The authors declare that they have no competing interests.

\section*{Data availability}
The data supporting the findings of this study are not publicly available because they are being used in ongoing follow-up research, but are available from the corresponding author upon reasonable request.

%% file: references.bib
@article{bi2024diffusionemis,
  author  = {Bi, Xueting and Chen, Yanjin and Li, Lianlin},
  title   = {{DiffusionEMIS: Diffusion Model for 3-D Electromagnetic Inverse Scattering}},
  journal = {IEEE Transactions on Geoscience and Remote Sensing},
  year    = {2024},
  volume  = {62},
  pages   = {1--12},
  doi     = {10.1109/TGRS.2024.3349681}
}

@inproceedings{ho2020ddpm,
  author    = {Ho, Jonathan and Jain, Ajay and Abbeel, Pieter},
  title     = {{Denoising Diffusion Probabilistic Models}},
  booktitle = {Advances in Neural Information Processing Systems},
  year      = {2020},
  volume    = {33},
  pages     = {6840--6851}
}

@inproceedings{guo2017calibration,
  author    = {Guo, Chuan and Pleiss, Geoff and Sun, Yu and Weinberger, Kilian Q.},
  title     = {{On Calibration of Modern Neural Networks}},
  booktitle = {Proceedings of the 34th International Conference on Machine Learning},
  series    = {Proceedings of Machine Learning Research},
  volume    = {70},
  pages     = {1321--1330},
  year      = {2017},
  publisher = {PMLR}
}

@inproceedings{geifman2017selective,
  author    = {Geifman, Yonatan and El-Yaniv, Ran},
  title     = {{Selective Classification for Deep Neural Networks}},
  booktitle = {Advances in Neural Information Processing Systems},
  volume    = {30},
  pages     = {4878--4887},
  year      = {2017}
}

@article{zhong2023msdcie,
  author  = {Zhong, Yu and Zardi, Francesco and Salucci, Marco and Oliveri, Giacomo and Massa, Andrea},
  title   = {{Multiscaling Differential Contraction Integral Method for Inverse Scattering Problems With Inhomogeneous Media}},
  journal = {IEEE Transactions on Microwave Theory and Techniques},
  year    = {2023},
  volume  = {71},
  number  = {9},
  pages   = {4064--4079},
  doi     = {10.1109/TMTT.2023.3251573}
}

@article{bevacqua2024support,
  author  = {Bevacqua, Martina Teresa and Isernia, Tommaso},
  title   = {{Support Reconstruction of Dielectric and Metallic Targets via the Contraction Integral Equation}},
  journal = {IEEE Transactions on Antennas and Propagation},
  year    = {2024},
  volume  = {72},
  number  = {3},
  pages   = {2643--2653},
  doi     = {10.1109/TAP.2024.3353314}
}

@article{guo2023physicsembeddedreview,
  author  = {Guo, Rui and Huang, Tianyao and Li, Maokun and Zhang, Haiyang and Eldar, Yonina C.},
  title   = {{Physics-Embedded Machine Learning for Electromagnetic Data Imaging: Examining Three Types of Data-Driven Imaging Methods}},
  journal = {IEEE Signal Processing Magazine},
  year    = {2023},
  volume  = {40},
  number  = {2},
  pages   = {18--31},
  doi     = {10.1109/MSP.2022.3198805}
}

@article{wei2019deeplearning,
  author  = {Wei, Zhun and Chen, Xudong},
  title   = {{Deep-Learning Schemes for Full-Wave Nonlinear Inverse Scattering Problems}},
  journal = {IEEE Transactions on Geoscience and Remote Sensing},
  year    = {2019},
  volume  = {57},
  number  = {4},
  pages   = {1849--1860},
  doi     = {10.1109/TGRS.2018.2869221}
}

@article{zhou2021improved,
  author  = {Zhou, Yulong and Zhong, Yu and Wei, Zhun and Yin, Tiantian and Chen, Xudong},
  title   = {{An Improved Deep Learning Scheme for Solving 2-D and 3-D Inverse Scattering Problems}},
  journal = {IEEE Transactions on Antennas and Propagation},
  year    = {2021},
  volume  = {69},
  number  = {5},
  pages   = {2853--2863},
  doi     = {10.1109/TAP.2020.3027898}
}

@article{shan2023neuralbim,
  author  = {Shan, Tao and Lin, Zhichao and Song, Xiaoqian and Li, Maokun and Yang, Fan and Xu, Shenheng},
  title   = {{Neural Born Iterative Method for Solving Inverse Scattering Problems: 2D Cases}},
  journal = {IEEE Transactions on Antennas and Propagation},
  year    = {2023},
  volume  = {71},
  number  = {1},
  pages   = {818--829},
  doi     = {10.1109/TAP.2022.3217333}
}

@article{liu2022somnet,
  author    = {Liu, Yu and Zhao, Hao and Song, Rencheng and Chen, Xudong and Li, Chang and Chen, Xun},
  title     = {{{SOM-Net}: Unrolling the Subspace-Based Optimization for Solving Full-Wave Inverse Scattering Problems}},
  journal   = {IEEE Transactions on Geoscience and Remote Sensing},
  year      = {2022},
  volume    = {60},
  pages     = {1--15},
  articleno = {2007715},
  doi       = {10.1109/TGRS.2022.3217162}
}

@article{guo2022physicsembedded,
  author  = {Guo, Rui and Lin, Zhichao and Shan, Tao and Song, Xiaoqian and Li, Maokun and Yang, Fan and Xu, Shenheng and Abubakar, Aria},
  title   = {{Physics Embedded Deep Neural Network for Solving Full-Wave Inverse Scattering Problems}},
  journal = {IEEE Transactions on Antennas and Propagation},
  year    = {2022},
  volume  = {70},
  number  = {8},
  pages   = {6148--6159},
  doi     = {10.1109/TAP.2021.3102135}
}

@inproceedings{qi2017pointnet,
  author    = {Qi, Charles R. and Su, Hao and Mo, Kaichun and Guibas, Leonidas J.},
  title     = {{{PointNet}: Deep Learning on Point Sets for 3D Classification and Segmentation}},
  booktitle = {Proceedings of the IEEE Conference on Computer Vision and Pattern Recognition},
  year      = {2017},
  pages     = {652--660}
}

@inproceedings{achlioptas2018pointcloud,
  author    = {Achlioptas, Panos and Diamanti, Olga and Mitliagkas, Ioannis and Guibas, Leonidas J.},
  title     = {{Learning Representations and Generative Models for 3D Point Clouds}},
  booktitle = {Proceedings of the 35th International Conference on Machine Learning},
  series    = {Proceedings of Machine Learning Research},
  year      = {2018},
  volume    = {80},
  pages     = {40--49},
  publisher = {PMLR}
}

@article{chen2023meshfree,
  author  = {Chen, Yanjin and Zhang, Hongrui and Cui, Tie Jun and Teixeira, Fernando L. and Li, Lianlin},
  title   = {{A Mesh-Free 3-D Deep Learning Electromagnetic Inversion Method Based on Point Clouds}},
  journal = {IEEE Transactions on Microwave Theory and Techniques},
  year    = {2023},
  volume  = {71},
  number  = {8},
  pages   = {3530--3539},
  doi     = {10.1109/TMTT.2023.3248174}
}

@article{bredies2010tgv,
  author  = {Bredies, Kristian and Kunisch, Karl and Pock, Thomas},
  title   = {{Total Generalized Variation}},
  journal = {SIAM Journal on Imaging Sciences},
  year    = {2010},
  volume  = {3},
  number  = {3},
  pages   = {492--526},
  doi     = {10.1137/090769521}
}

@article{khorashadizadeh2023injective,
  author  = {Khorashadizadeh, AmirEhsan and Khorashadizadeh, Vahid and Eskandari, Sepehr and Vandenbosch, Guy A. E. and Dokmani{\'c}, Ivan},
  title   = {{Deep Injective Prior for Inverse Scattering}},
  journal = {IEEE Transactions on Antennas and Propagation},
  year    = {2023},
  volume  = {71},
  number  = {11},
  pages   = {8894--8906},
  doi     = {10.1109/TAP.2023.3312818}
}

@article{gao2025pnp,
  author  = {Gao, Lingqi and Bagci, Hakan},
  title   = {{An Electromagnetic Inversion Scheme Regularized by Deep Plug-and-Play Denoiser}},
  journal = {IEEE Transactions on Antennas and Propagation},
  year    = {2025},
  volume  = {73},
  number  = {12},
  pages   = {10452--10461},
  doi     = {10.1109/TAP.2025.3614886}
}

@book{cover2006elements,
  author    = {Cover, Thomas M. and Thomas, Joy A.},
  title     = {{Elements of Information Theory}},
  edition   = {2},
  publisher = {Wiley-Interscience},
  address   = {Hoboken, NJ},
  year      = {2006},
  doi       = {10.1002/047174882X}
}
